\documentclass{article}

\usepackage[T1]{fontenc}
\usepackage{lmodern}
\usepackage[english]{babel}
\usepackage{amsthm}
\usepackage{amsmath}
\usepackage{amssymb}

\usepackage{enumitem}
\usepackage[colorlinks]{hyperref}
\usepackage{indentfirst}
\usepackage{tikz}
\usepackage{needspace,comment}
\hypersetup{pdftitle={A proof of the Average Degree Conjecture for edge-Delta-critical multigraphs},
  pdfauthor={Guantao Chen, Yuying Ma, Yimo Su, Shengze Wang}}
\newtheorem{definition}{Definition}[section]
\newtheorem{theorem}[definition]{Theorem}
\newtheorem{lemma}[definition]{Lemma}
\newtheorem{claim}{Claim}[section]

\newtheorem{conjecture}{Conjecture}

\title{A proof of the Average Degree Conjecture\\for edge-$\Delta$-critical multigraphs}
\date{\relax}
\author{
Guantao Chen\thanks{
Department of Mathematics and Statistics, Georgia State University, Atlanta, GA 30303.
Email addresses: \texttt{\{gchen, yma29, ysu12, swang85\}@gsu.edu}.}
\and
Yuying Ma\footnotemark[1]
\and
Yimo Su\footnotemark[1]
\and
Shengze Wang\footnotemark[1]
}

\begin{document}
\maketitle

\begin{abstract}
Let $G$ be a loopless multigraph with maximum degree $\Delta(G)$ and chromatic index $\chi'(G)$. We call $G$ \emph{edge-$\Delta$-critical} if $\Delta(G)=\Delta$, $\chi'(G)=\Delta+1$, and $\chi'(H) \le \Delta$ for every proper subgraph $H$ of $G$. We prove that every edge-$\Delta$-critical multigraph $G$ with $\Delta\geq 2$ has average degree at least $(2\Delta+2)/3$, confirming a conjecture we previously proposed. This bound is best possible.

\vspace{0.3cm}
\end{abstract}

\section{Introduction}\label{sec:intro}
All graphs considered in this paper are finite, undirected, and loopless, but may contain parallel edges, unless otherwise specified. Let $G$ be a graph with vertex set $V(G)$ and edge set $E(G)$. We denote its maximum degree, minimum degree and average degree by $\Delta(G)$, $\delta(G)$ and $\overline d(G)$, respectively. For a positive integer $k$, let $[k]:=\{1,\ldots,k\}$. A \emph{(proper) $k$-edge-coloring} of $G$ is a mapping $\varphi:E(G)\to[k]$ such that for each $i \in [k]$, the color class $\varphi^{-1}(i)$ is a matching (that is, a set of edges no two of which share a common vertex). The \emph{chromatic index} $\chi'(G)$ of $G$ is the minimum $k$ for which $G$ admits a $k$-edge-coloring. A graph $G$ is \emph{edge-$k$-critical} if $\chi'(G)=k+1$ and $\chi'(H)\leq k$ for every proper subgraph $H$ of $G$. When $k=\Delta(G)=\Delta$, we call $G$ \emph{edge-$\Delta$-critical}.

Let $G$ be an edge-$k$-critical graph of order $n$ and maximum degree $\Delta$. If $k\geq\Delta+1$, the confirmed Goldberg--Seymour conjecture~\cite{CHYZ,CJZ,Jing} implies that $G$ contains a subgraph $H$ of odd order with $2|E(H)|>k(|V(H)|-1)$. Since each matching in $H$ has at most $(|V(H)|-1)/2$ edges, $H$ is not $k$-edge-colorable. By criticality, $H=G$, so $n$ is odd. Moreover, $G-e$ is $k$-edge-colorable for every $e\in E(G)$, and hence $|E(G)|=k(n-1)/2+1$. Since $n\geq 3$, it follows that
\[
    \overline d(G)=k\left(1-\frac{1}{n}\right)+\frac{2}{n}
    \geq \frac{2(k+1)}{3}>\frac{2(\Delta+1)}{3}.
\]
Thus, to establish the lower bound $2(\Delta+1)/3$ on the average degree of all edge-$k$-critical multigraphs with $k\geq\Delta$, it suffices to consider the case $k=\Delta$.

In 1968, Vizing~\cite{vizing1968} conjectured that every edge-$\Delta$-critical simple graph $G$ with $\Delta \ge 3$ satisfies
\[
    \overline{d}(G)\geq \Delta-1+\frac{3}{|V(G)|}.
\]
For lower bounds when $\Delta=3,4,5,6,7,8$, see Jakobsen~\cite{Jakobsen}, Fiorini and Wilson~\cite{FW}, Kayathri~\cite{Kayathri}, Luo, Miao and Zhao~\cite{LMZ}, Cao, Luo, Miao and Zhao~\cite{CLMZ}, and Miao and Sun~\cite{MS}, respectively.
For~further~results, see Fiorini~\cite{Fiorini}, Clark and Haile~\cite{ClarkHaile}, Haile~\cite{Haile}, Sanders and Zhao~\cite{SZ}, Woodall~\cite{WoodallI,Woodall}, Cao~et~al.~\cite{CCJLL}, Cao and Chen~\cite{CC,CCII}, and Chen, Folz and Shan~\cite{CFS}.

For every integer $\Delta\geq 2$, there exists an edge-$\Delta$-critical graph with average degree exactly $2(\Delta+1)/3$. Indeed, for any integer $a$ with $1\leq a\leq\Delta-1$, let $G$ be a triangle with edge multiplicities $a$, $\Delta-a$, and $1$. Then $\Delta(G)=\Delta$, and the $\Delta+1$ edges of $G$ are pairwise incident. Thus $G$ is edge-$\Delta$-critical and $\overline d(G)=2(\Delta+1)/3$.

In~\cite{CMSW}, we conjectured that no edge-$\Delta$-critical multigraph has smaller average degree.

\begin{conjecture}[Chen, Ma, Su and Wang {\cite{CMSW}}]
Every edge-$\Delta$-critical graph $G$ with $\Delta\ge 2$ satisfies $\overline d(G)\ge (2\Delta+2)/3$.
\end{conjecture}

In the same paper, it was shown that
\[
\overline d(G)\ge
\min\left\{\frac{\Delta+\sqrt{2\Delta-1}}{2},
            \frac{\sqrt{17}-3}{2}(\Delta+1)\right\},
\]
and a stronger bound was obtained under a restriction on the maximum edge multiplicity. The conjecture was also verified for $2\le\Delta\le8$. 

In this paper, we prove the conjecture.

\begin{theorem}\label{thm:main}
Every edge-$\Delta$-critical graph $G$ with $\Delta\geq 2$ satisfies $\overline{d}(G)\geq\frac{2\Delta+2}{3}$.
\end{theorem}

We use the discharging method to prove our main theorem. However, the triangle above illustrates a difficulty in redistributing charge to vertices of very small degree. When $a = 1$, the vertex of degree two requires $2(\Delta+1)/3-2$ additional units of charge, although it has only two incident edges. To overcome this difficulty, we use a two-round discharging argument in which additional charge is transferred to low-degree vertices through edges joining high-degree vertices.

In Section~\ref{sec:prelim}, we introduce the notation
and give several lemmas used in the proof. In Section~\ref{sec:proof}, we prove Theorem~\ref{thm:main} using the discharging method. Section~\ref{sec:tree} is devoted to the proof of the main structural lemma used in the discharging argument.

\section{Preliminaries}\label{sec:prelim}

We first introduce some basic notation. For a graph $G$ and $S,T \subseteq V(G)$, let $E_G(S,T)$ denote the set of edges with one endvertex in $S$ and the other in $T$. For $x,y\in V(G)$, we write $E_G(x,T)$ and $E_G(x,y)$ for $E_G(\{x\},T)$ and $E_G(\{x\},\{y\})$, respectively. Let $E_G(x)$ be the set of edges incident with $x$, and define $\mu_G(xy):=|E_G(x,y)|$. For $F\subseteq E(G)$, let $V_G(F)$ denote the set of endvertices of the edges in $F$. We omit the subscript $G$ when there is no ambiguity. We write $xy$ for a specified edge in $E(x,y)$ when its choice is clear from the context.

\subsection{Edge-coloring tools}
Let $G$ be an edge-$\Delta$-critical graph, $e\in E(x,y)$, and $\varphi\in\mathcal C^\Delta(G-e)$, where $\mathcal C^k(G)$ denotes the set of all $k$-edge-colorings of $G$. For $v\in V(G)$, denote by $\varphi(v)$ the set of colors on the edges incident with $v$ under $\varphi$, and let $\overline\varphi(v):=[\Delta]\setminus\varphi(v)$. A set of vertices is \emph{$\varphi$-elementary} if their sets of missing colors are pairwise disjoint. Since $\varphi$ cannot be extended to a $\Delta$-edge-coloring of $G$, the set $\{x,y\}$ is $\varphi$-elementary. Moreover, neither $\overline\varphi(x)$ nor 
$\overline\varphi(y)$ contains any of the $\mu(xy)-1$ colors used on $E(x,y)\setminus\{e\}$. Hence $$d(x)+d(y)\geq\Delta+1+\mu(xy).$$

For two distinct colors $\alpha,\beta$, denote by $P_v(\alpha,\beta,\varphi)$ the component containing $v$ in the spanning subgraph of $G-e$ formed by the edges 
colored $\alpha$ or $\beta$ under $\varphi$. We call such a component an \emph{$(\alpha,\beta)$-chain}. Interchanging $\alpha$ and $\beta$ on such a chain is 
called a \emph{Kempe change}. If $\alpha\in\overline\varphi(x)$ and $\beta\in\overline\varphi(y)$, then $P_x(\alpha,\beta,\varphi)$ is a path with endvertices $x$ and $y$; otherwise, a Kempe change on this path would allow us to color $e$.

We recall two classical results concerning multi-fans and Kierstead paths. A \emph{multi-fan} at $y$ with respect to $e$ and $\varphi$ is a sequence $F=(e_1,y_1,\ldots,e_p,y_p)$, where $e_1=e$, $y_1=x$, the edges $e_i\in E(y,y_i)$ are distinct, and for each $i\ge2$ the color $\varphi(e_i)$ is missing at some $y_j$ with $j<i$. The vertices $y_i$ need not be distinct. Let $V(F):=\{y_1,\ldots,y_p\}$.

\begin{lemma}[Stiebitz, Scheide, Toft and Favrholdt{\cite{SSTF}}]\label{lem:fan}
Let $F$ be a multi-fan at $y$ with respect to $e$ and $\varphi$.
The following hold:
\begin{enumerate}
    \item[\rm (a)] $V(F)\cup\{y\}$ is $\varphi$-elementary.
    \item[\rm (b)] If $F$ is a maximal multi-fan at $y$ with respect to $e$ and $\varphi$, then $|V(F)| \ge 2$ and
    $$
    |E(y,V(F))|\ge 2+\sum_{v\in V(F)}(\Delta-d(v)).
	$$
\end{enumerate}
\end{lemma}

%In particular, if $\varphi(yz)\in\overline\varphi(x)$, the multi-fan consisting of $e$ and $yz$ gives
%\begin{equation}\label{eq:triple}
%d(x)+d(y)+d(z)\ge 2\Delta+2.
%\end{equation}

A \emph{Kierstead path} with respect to $e$ and $\varphi$, introduced by Kierstead~\cite{Kierstead}, is a sequence $K=(x,e,y_1,e_1,y_2,\ldots,e_{p-1},y_p)$, where $p\ge1$, $y_1=y$, the vertices $x,y_1,\ldots,y_p$ are distinct,
$e_i\in E(y_i,y_{i+1})$ for each $i\in[p-1]$, and for each $i\in[p-1]$, the color $\varphi(e_i)$ is missing at $x$ or at some $y_j$ with $1\le j < i$. The following lemma concerns Kierstead paths on four vertices.

\begin{lemma}[Kostochka and Stiebitz, see {\cite{SSTF}}] \label{lem:kier}
If $K=(x,e,y,e_1,z,e_2,w)$ is a Kierstead path with respect to $e$ and $\varphi$, then $d(x)+d(y)+d(z)+d(w)\geq 3\Delta+1$.
\end{lemma}

\subsection{Structural lemmas}

In this subsection, we introduce two lemmas that will be used
in our discharging argument. To this end, set $H:=(\Delta+1)/3$
and partition $V(G)$ into three sets:
\[
\begin{aligned}
X_s&=\{v\in V(G):d(v)<H\},\\
X_m&=\{v\in V(G):H\le d(v)<2H\},\\
X_h&=\{v\in V(G):d(v)\ge 2H\}.
\end{aligned}
\]
We call the vertices in $X_s$, $X_m$ and $X_h$
\emph{small}, \emph{medium} and \emph{high}, respectively.
Since $d(x)+d(y)\ge\Delta+1+\mu(xy)$ whenever $x$ and $y$
are adjacent, every neighbor of a small vertex is high.

For each vertex $v\in V(G)$, define
\[
    p_v:=\Delta-d(v)+|E(v,X_s)|,\qquad
    \ell_v:=\Delta-d(v)+|E(v,X_s\cup X_m)|.
\]
Thus $\Delta-p_v$ and $\Delta-\ell_v$ are the numbers of
edges joining $v$ to non-small vertices and high vertices,
respectively.

Given a vertex $x\in X_s$, an edge $e=xy$, and a coloring $\varphi\in\mathcal C^\Delta(G-e)$, for
$S\in\{X_s,X_s\cup X_m\}$ and $v\in V(G)\setminus\{x\}$, define
\[
    B_v(S,\varphi):=\overline\varphi(v)\cup
    \{\varphi(f):f\in E(v,S\setminus\{x\})\}.
\]We omit $\varphi$ when there is no ambiguity.
Since $x\in S$ and
$|\overline\varphi(v)|=\Delta-d(v)+\mathbf{1}_{\{v=y\}}$,
we have
$$
|B_v(X_s)|=p_v-\mu(xv)+\mathbf{1}_{\{v=y\}},\qquad
|B_v(X_s\cup X_m)|=\ell_v-\mu(xv)+\mathbf{1}_{\{v=y\}}.
$$

\begin{lemma}\label{lem:pair}
Let $G$ be an edge-$\Delta$-critical graph with $X_s \neq \emptyset$. Let $x\in X_s$, $e\in E(x,y)$ and $\varphi\in\mathcal C^\Delta(G-e)$. If $\varphi(f)\in\overline\varphi(x)$ for some $f\in E(y,z)$, then the following hold:
\begin{enumerate}
    \item[\rm (a)] $y,z\in X_h$, and
    $B_y(X_s\cup X_m)$, $B_z(X_s\cup X_m)$ and
    $\overline\varphi(x)$ are pairwise disjoint.
    \item[\rm (b)]
    \[
    \ell_y,\ell_z\le d(x)-1,\qquad
    \ell_y+\ell_z\le d(x)-2+\mu(xy)+\mu(xz).
    \]
\end{enumerate}
\end{lemma}

\begin{proof}
Since $x\in X_s$, we have $y\in X_h$. By Lemma~\ref{lem:fan}(a), every color in
$\overline\varphi(x)$ appears at both $y$ and $z$. For each edge $g\in E(y,u)$ with
$\varphi(g)\in\overline\varphi(x)$, we have $d(u)\ge 2\Delta+2-d(x)-d(y)>2H$.
Thus $z\in X_h$. Similarly, for each edge $g\in E(z,u)$ with $\varphi(g)\in\overline\varphi(x)$ and $u\ne y$, we have $u \ne x$, and hence $(x,e,y,f,z,g,u)$ is a Kierstead path. By Lemma~\ref{lem:kier}, $d(u)\ge 3\Delta+1-d(x)-d(y)-d(z)>2H$. Thus every color in $\overline\varphi(x)$ appears
at both $y$ and $z$ on edges to vertices in $X_h$.
Consequently, for each $v\in\{y,z\}$, 
\[
B_v(X_s\cup X_m)\cap\overline\varphi(x)=\emptyset
\quad\text{and}\quad
\ell_v=\Delta-|E(v,X_h)|
\le\Delta-|\overline\varphi(x)|=d(x)-1.
\]

We now show that $B_y(X_s\cup X_m)\cap B_z(X_s\cup X_m)=\emptyset$.
Suppose, to the contrary, that there is a color $\beta\in B_y(X_s\cup X_m)\cap B_z(X_s\cup X_m)$. We may assume that $\beta\in\overline\varphi(y)$. Otherwise, there is an edge $yy'$ of color $\beta$ with $y'\in (X_s\cup X_m)\setminus\{x\}$.
Since $|\overline{\varphi}(y)| \ge 1$, we may choose $\theta\in\overline\varphi(y)$. Since $y'\notin X_h$, we have $\beta\notin\overline\varphi(x)$. Together with $d(x)+d(y')\le\Delta$, this gives
\[
|\overline\varphi(x)\cap\overline\varphi(y')|
\ge|\overline\varphi(x)|-(d(y')-1)
=\Delta+2-d(x)-d(y')\ge2.
\]
Choose a color $\alpha\in \overline\varphi(x)\cap\overline\varphi(y')$
different from $\varphi(f)$. If $\theta \notin \overline\varphi(y')$, interchange
$\theta$ and $\alpha$ on $P_{y'}(\theta,\alpha,\varphi)$. Since $P_x(\theta,\alpha,\varphi)$ has endvertices $x$ and $y$, this Kempe change does not affect the colors at $x$ or $y$. Now $\theta$ is missing at both $y$ and $y'$, so we may
recolor $yy'$ with $\theta$. These changes do not affect the color of $f$, and
$\beta$ still belongs to $B_y(X_s\cup X_m)\cap B_z(X_s\cup X_m)$. Thus we may assume that $\beta\in\overline\varphi(y)$. By Lemma~\ref{lem:fan}(a),
$\beta\notin\overline\varphi(z)$, so there is an edge $zz'$ of color $\beta$ with $z'\in (X_s\cup X_m)\setminus\{x\}$. Then, by Lemma~\ref{lem:kier},
$d(x)+d(z')\ge 3\Delta+1-d(y)-d(z)\ge\Delta+1$,
a contradiction. Thus $B_y(X_s\cup X_m)\cap B_z(X_s\cup X_m)=\emptyset$. 

Therefore, $B_y(X_s\cup X_m)$, $B_z(X_s\cup X_m)$ and $\overline\varphi(x)$ are pairwise disjoint. This proves (a). Consequently, $|B_y(X_s\cup X_m)|+|B_z(X_s\cup X_m)|\le\Delta-|\overline\varphi(x)|=d(x)-1$. By the definitions of $B_y(X_s\cup X_m)$ and $B_z(X_s\cup X_m)$, we obtain $\ell_y+\ell_z\le d(x)-2+\mu(xy)+\mu(xz)$, completing the proof of (b).
\end{proof}

For each $x\in X_s$, let $\mathcal E_x$ consist of
all edges $f$ with endvertices $u, v\in X_h$ such that $$p_u+p_v<2\bigl(\mu(xu)+\mu(xv)\bigr).$$
Since $\sum_{x\in X_s}\bigl(\mu(xu)+\mu(xv)\bigr)\le p_u+p_v$, the sets $\mathcal E_x$, $x\in X_s$, are pairwise disjoint.

The following lemma provides a lower bound on the number of edges in $\mathcal E_x$ satisfying the inequalities in Lemma~\ref{lem:pair}(b). Its proof is deferred to Section~\ref{sec:tree}.

\begin{lemma}\label{lem:main}
Let $G$ be an edge-$\Delta$-critical graph with $X_s\neq\emptyset$. For each $x\in X_s$, there are at least $\Delta+3-d(x)-|N(x)|$ edges in $\mathcal E_x$ whose endvertices $u$ and $v$ satisfy
$$
    \ell_u,\ell_v\le d(x)-1,\qquad
    \ell_u+\ell_v\le d(x)-2+\mu(xu)+\mu(xv).
$$
\end{lemma}

\section{Proof of Theorem~\ref{thm:main}}\label{sec:proof}

Let $G$ be an edge-$\Delta$-critical graph. Assign to each vertex $v$ an initial charge $M_0(v)=d(v)$. We redistribute the charge in two steps. For $i=1,2$, denote by $M_i(v)$ the charge at $v$ after the $i$th step. We show that $M_2(v)\ge 2H$ for every vertex $v$.

\subsection{First round of discharging}

For $x\in X_s\cup X_m$ and $v\in X_h$, define $q_x:=\min\{H,2H-d(x)\}$ and $c_v:=d(v)-2H$. For each $v\in N(x)\cap X_h$, let $$
R(v, x):= \frac{c_v}{H+c_v-q_x}, \qquad R_x:=\sum_{v\in N(x)\cap X_h}\mu(vx)R(v,x).$$
Since $q_x\le 2H-d(x)$ and $d(x)+d(v) \ge \Delta+1+\mu(xv)$, we have $H+c_v-q_x\ge\mu(xv)>0$. Also, since $q_x \le H$, we have $R(v,x)\le 1$, with equality if and only if $q_x=H$.

\noindent\textbf{Rule 1.}
For each $x\in X_s\cup X_m$ and $v\in N(x)\cap X_h$,
the vertex $v$ sends \(\frac{q_xR(v,x)}{\max\{q_x,R_x\}}\)
units of charge to $x$ along each edge in $E(v,x)$.

By Rule 1, each vertex $x\in X_s\cup X_m$ receives $\min\{q_x,R_x\}$ units of charge, and the charge sent along each edge is at most one unit. In particular, for every $x\in X_s$, we have $q_x=H$ and $N(x)\subseteq X_h$, which imply $R_x=d(x)<q_x$. Thus $M_1(x)=2d(x)$. 

The following two claims show that $M_1(v)\ge 2H$ for every $v\in X_m\cup X_h$.

\begin{claim}\label{cl:medium}
For every $x\in X_m$, we have $R_x\ge q_x$ and hence $M_1(x)=2H$.
\end{claim}
\begin{proof}
Since $x\in X_m$, we have $q_x = 2H-d(x)$. Let $w\in N(x)$ be a vertex of minimum degree and set $a := d(w)-2H$. Since $q_x\le H$, the function $R(v,x) = \tfrac{c_v}{H+c_v-q_x}$ is nondecreasing in $c_v$. If $a\ge q_x/2$, all neighbors of $x$ are high and $c_v \ge q_x/2$ for each $v \in N(x)$. Thus
\[
R(v,x) \ge \frac{q_x/2}{H+q_x/2-q_x} =\frac{q_x}{2H-q_x},
\]
which implies that $R_x\ge \tfrac{d(x)q_x}{2H-q_x}=q_x$.

Suppose $a<q_x/2$. Let $e\in E(x,w)$ and $\varphi\in\mathcal C^\Delta(G-e)$. Since $\overline\varphi(w)\cap\overline\varphi(x)=\emptyset$ and $|\overline{\varphi}(w)| = \Delta+1-d(w) = H-a$, there are $H-a$ edges $f \in E(x)\setminus\{e\}$ with
$\varphi(f) \in \overline\varphi(w)$. For each such edge $f$ with endvertices $x$ and $z$, $(e,w,f,z)$ is a multi-fan at $x$. By Lemma~\ref{lem:fan}(a), we have $d(z)\ge 2\Delta+2-d(x)-d(w)=2H+q_x-a$. Hence $z \in X_h$ and $c_z \ge q_x - a$. Consequently, each of these edges contributes at least $(q_x-a)/(H-a)$ to $R_x$. If $a \le 0$, then $R_x \ge (H-a)\frac{q_x-a}{H-a} = q_x-a \ge q_x$. Otherwise, $0 < a < q_x/2$. By the choice of $w$, every neighbor of $x$ is high, and each of the remaining $d(x)-(H-a)=H+a-q_x$ edges incident with $x$ contributes at least $a/(H+a-q_x)$. Thus
\[
R_x\ge (H-a)\frac{q_x-a}{H-a}+(H+a-q_x)\frac{a}{H+a-q_x}=q_x.
\]
In each case, we have $R_x\ge q_x$ and hence
$M_1(x)=d(x)+q_x=2H$.
\end{proof}

\begin{claim}\label{cl:high}
If $v\in X_h$, then $M_1(v)\ge 2H$.
\end{claim}

\begin{proof}
We may assume that $v$ has a neighbor in $X_s\cup X_m$. Let $x\in N(v)\cap(X_s\cup X_m)$ be a vertex with maximum $q_x$. Let $e\in E(v,x)$, $\varphi\in\mathcal C^\Delta(G-e)$, and $F$ be a maximal multi-fan at $v$ with respect to $e$ and $\varphi$.

Suppose that $V(F)\cap(X_s\cup X_m)=\{x\}$. By the maximality of $F$, all $|\overline\varphi(x)|=3H-d(x)\ge H+q_x$ colors missing at $x$ appear on edges from $v$ to $V(F)\setminus\{x\} \subseteq X_h$. Thus $|E(v,X_s\cup X_m)| \le d(v)-(H+q_x)=H+c_v-q_x$. By the choice of $x$, for every $u \in N(v)\cap(X_s\cup X_m)$, we have $q_u \le q_x$ and
\[
R(v,u)=\frac{c_v}{H+c_v-q_u}
\le\frac{c_v}{H+c_v-q_x}.
\]
Hence, by Rule~1, the total charge sent by $v$
is at most $(H+c_v-q_x)\tfrac{c_v}{H+c_v-q_x}=c_v$, and therefore $M_1(v)\ge d(v)-c_v=2H$.

Now suppose that $|V(F) \cap (X_s\cup X_m)| \ge 2$. For each $u\in X_s\cup X_m$, we have $\Delta-d(u)=H-1+(2H-d(u))\ge H-1+\frac13$. If $V(F)$ contains at least three vertices in $X_s\cup X_m$, then by Lemma~\ref{lem:fan}(b), $|E(v,V(F))|\ge 2+3(H-1)+1=3H>\Delta$, a contradiction. Thus $V(F) \cap (X_s\cup X_m)=\{x,w\}$ for some $w$. Again by Lemma~\ref{lem:fan}(b), $|E(v,V(F))|\ge 2H+(2H-d(x))+(2H-d(w))$.
Since $|E(v,V(F))| \le \Delta$, neither $x$ nor $w$ is small. Hence $x, w \in X_m$ and $|E(v,V(F))| \ge 2H+q_x+q_w$. It follows that
\[
|E(v,(X_s\cup X_m)\setminus\{x,w\})| \le d(v)-|E(v,V(F))| \le c_v-q_x-q_w.
\] 
By Claim~\ref{cl:medium}, the total charge sent by $v$ to $x$ and $w$ is at most $q_x+q_w$. Since $v$ sends at most one unit of charge along each edge to $(X_s \cup X_m)\setminus \{x,w\}$ by Rule~1, the total charge sent by $v$ is at most $q_x+q_w+(c_v-q_x-q_w)=c_v$. Therefore $M_1(v)\ge d(v)-c_v=2H$.
\end{proof}

After applying Rule~1, we have $M_1(v) = 2d(v)$ for every $v \in X_s$, $M_1(v) = 2H$ for every $v\in X_m$, and $M_1(v)\ge 2H$ for every $v\in X_h$.

\subsection{Second round of discharging}

If $X_s=\emptyset$, we are done. Thus we may assume that $X_s \ne \emptyset$. Each $x \in X_s$ still needs $2(H-d(x))$ units of charge. To this end, we redistribute charge from the endvertices of edges in $\mathcal E_x$ to $x$.

\noindent\textbf{Rule 2.}
For each $x\in X_s$ and each edge in $\mathcal E_x$, each endvertex $v$ of that edge sends $\tfrac{M_1(v)-2H}{\Delta-\ell_v}$ units of charge to $x$.

Since the sets $\mathcal E_x$, $x \in X_s$, are pairwise disjoint and each edge in these sets joins two high vertices, each high vertex $v$ sends charge at most $|E(v, X_h)| = \Delta-\ell_v$ times under Rule~2, and hence sends at most $M_1(v)-2H$ units of charge. Since medium vertices are not involved in Rule~2, we have $M_2(v)\ge 2H$ for every $v\in X_m\cup X_h$. It remains to show that $M_2(x)\ge 2H$ for every $x\in X_s$. 

Let $x\in X_s$. By Lemma~\ref{lem:main}, we may choose $\Delta+3-d(x)-|N(x)|$ distinct edges in $\mathcal E_x$ such that the endvertices $u$ and $v$ of each of these edges satisfy 
$$
\ell_u,\ell_v\le d(x)-1,\qquad
\ell_u+\ell_v\le d(x)-2+\mu(xu)+\mu(xv).
$$
Let $f$ be any of these edges with endvertices $u$ and $v$. Clearly, $u,v \in X_h$, and $2d(x)-2-\ell_u-\ell_v \ge d(x)-\mu(xu)-\mu(xv) \ge |N(x)|-2$,
where the last inequality holds since $\mu(xz) \ge 1$ for every $z\in N(x)\setminus\{u,v\}$.

As $u$ sends at most one unit of charge along each edge
to $X_s\cup X_m$ under Rule~1, we have
$M_1(u)-2H\ge d(u)-|E(u,X_s\cup X_m)|-2H
=H-1-\ell_u$.
Thus, for the edge $f$, the charge sent by $u$ to $x$
under Rule~2 is at least
$$\frac{H-1-\ell_u}{\Delta-\ell_u} =\frac{H-d(x)}{\Delta+1-d(x)}
+\frac{2H(d(x)-1-\ell_u)}{(\Delta+1-d(x))(\Delta-\ell_u)}
\ge \frac{H-d(x)}{\Delta+1-d(x)} +\frac{2(d(x)-1-\ell_u)}
{3(\Delta+1-d(x))},$$
where the last inequality follows from $\Delta-\ell_u<3H$ and $\ell_u \le d(x)-1$. Similarly, the charge sent by $v$ to $x$ for the edge $f$ is at least
\[
\frac{H-d(x)}{\Delta+1-d(x)}
+\frac{2(d(x)-1-\ell_v)}{3(\Delta+1-d(x))}.
\]
Since $2d(x)-2-\ell_u-\ell_v \ge |N(x)|-2$, the total charge sent by $u$ and $v$ to $x$ for the edge $f$ is at least 
\[
\frac{2(H-d(x))}{\Delta+1-d(x)}
+\frac{2(2d(x)-2-\ell_u-\ell_v)}
{3(\Delta+1-d(x))} \ge \frac{2(H-d(x))}{\Delta+1-d(x)}
+\frac{2(|N(x)|-2)}{3(\Delta+1-d(x))}.
\]
Summing over the $\Delta+3-d(x)-|N(x)|$ chosen edges, we obtain
\[
\begin{aligned}
M_2(x)
&\ge 2d(x)+(\Delta+3-d(x)-|N(x)|)\frac{2(3H-3d(x)+|N(x)|-2)}{3(\Delta+1-d(x))}\\
&=2H+ \frac{2(|N(x)|-2)(2d(x)-|N(x)|+2)}{3(\Delta+1-d(x))}\\
&\ge 2H,
\end{aligned}
\]
where the last inequality follows from $2 \le |N(x)|\le d(x)$, since $G$ is 2-connected. Therefore $M_2(v) \ge 2H$ for every $v \in V(G)$, thereby proving Theorem~\ref{thm:main}.
\qed

\section{Proof of Lemma~\ref{lem:main}}\label{sec:tree}
Let $G$ be an edge-$\Delta$-critical graph with $X_s\ne\emptyset$. Throughout this section, fix $x\in X_s$. 
%To prove Lemma~\ref{lem:main}, we first introduce admissible sequences and show how to move the uncolored edge along such a sequence while preserving a prescribed color class. We then construct an auxiliary rooted tree from these sequences and use it to find sufficiently many edges in $\mathcal E_x$ satisfying the required inequalities.

\subsection{Changing the uncolored edge}\label{sec:change}

Let $m:=\lfloor\Delta/3\rfloor$. Then, $m = \lceil H\rceil-1$ and $d(v) \le m$ for every $v \in X_s$. Let $y_0\in N(x)$, $e_0\in E(x,y_0)$ and
$\varphi\in\mathcal C^\Delta(G-e_0)$.
Let $y_0,y_1,\ldots,y_n$ be a sequence of distinct
neighbors of $x$. For each $i \in [n]$, let $e_i \in E(x,y_i)$ and $\beta_i:=\varphi(e_i)$.
We call the sequence $(y_0,e_0,y_1,e_1,\ldots,y_n,e_n)$
\emph{admissible} if, for each $i\in[n]$, one of the
following two types is specified and the corresponding
condition is satisfied.

\noindent (A1) $\beta_i\in B_{y_{i-1}}(X_s,\varphi)$.

\noindent (A2) There is a specified vertex $z_i \in X_h$ and a specified edge $f_i\in E(y_{i-1},z_i)$ such that $\varphi(f_i)\in\overline\varphi(x)$ and
$\beta_i\in B_{z_i}(X_s,\varphi)$.

For each step of type~(A2), we call $\alpha_i := \varphi(f_i)$ its \emph{label}. We require the labels $\alpha_i$ to be pairwise distinct, but the vertices $z_i$ need not be distinct. Let $P$ denote the set of these labels. A step of type~(A1) has no label. 

The following lemma shows how an admissible sequence can be used to change the uncolored edge.

\begin{lemma}\label{lem:change}
Let $y_0\in N(x)$, $e_0\in E(x,y_0)$ and
$\varphi\in\mathcal C^\Delta(G-e_0)$.
Let $(y_0,e_0,\ldots,y_n,e_n)$ be an admissible
sequence with respect to $\varphi$ with label set $P$. For every $\rho \in \overline\varphi(x)\setminus P$, the following hold.
\begin{enumerate}
    \item[\rm (a)] There exists $\psi\in\mathcal C^\Delta(G-e_n)$ such that $\psi^{-1}(\rho)=\varphi^{-1}(\rho)$.

    \item[\rm (b)] There exist a vertex $w\in X_h$ and an edge $f^* \in E(y_n,w)$ with $\varphi(f^*)=\rho$ such that
    \[
    \ell_{y_n},\ell_w\le d(x)-1,\qquad
    \ell_{y_n}+\ell_w
    \le d(x)-2+\mu(xy_n)+\mu(xw),
    \]
    and
    \[
    B_{y_n}(X_s,\varphi)\cap\overline\varphi(x)
    =B_w(X_s,\varphi)\cap\overline\varphi(x)
    =\emptyset.
    \]
\end{enumerate}
\end{lemma}

\begin{proof}
We proceed by induction on $n$.
If $n=0$, then (a) holds by taking $\psi=\varphi$,
and (b) follows from Lemma~\ref{lem:pair}.
Thus we may assume that $n\ge1$.

Let $\theta\in\overline\varphi(y_0)$.
Suppose first that $\theta=\beta_j$ for some $j \in[n]$. Uncolor $e_j$ and color $e_0$ with $\theta$.
The resulting coloring preserves every color class in
$\overline\varphi(x)$, and $(y_j,e_j,\ldots,y_n,e_n)$
remains admissible. Hence, by the induction hypothesis
and the preservation of these color classes, both
(a) and (b) hold. We may therefore assume that $\theta\notin\{\beta_1,\ldots,\beta_n\}$.

To apply the induction hypothesis, we first show that there exists a $\Delta$-edge-coloring of $G-e_1$ under which $(y_1,e_1,\ldots,y_n,e_n)$ remains admissible. Since $|P| \le n \le d(x)-1$, let $Q \subseteq \overline\varphi(x)$ be a set of at most $d(x)+1$ colors containing $P\cup\{\rho\}$. In doing so, we will also preserve every color class in $Q$, except possibly that of $\alpha_1$ if the first step is of type~(A2).

We will repeatedly use the following observation. If $v\in X_s\setminus\{x\}$ has an incident edge whose color lies outside $\overline\varphi(x)\setminus Q$, then at least
$|\overline\varphi(x)|-|Q|-(m-1) \ge \Delta+1-2d(x)-m \ge 1$
colors in $\overline\varphi(x) \setminus Q$ are missing at $v$. Let $\lambda$ be such a color. If $\theta \in \varphi(v)$, then interchange $\theta$ and $\lambda$ on the $(\theta,\lambda)$-chain through $v$. Since $\lambda \in \overline{\varphi}(x)$ and $\theta \in \overline{\varphi}(y_0)$, the $(\theta,\lambda)$-chain through $x$ has endvertices $x$ and $y_0$, and hence this Kempe change avoids both $x$ and $y_0$ and makes $\theta$ missing at $v$.
Similarly, if the first step is of type~(A2), any $(\theta,\alpha_1)$-chain having an endvertex other than $x$ and $y_0$ avoids $x$, $y_0$ and the edge $f_1$.

\medskip
\noindent\textbf{Case 1.}
The first step is of type~(A1).

Since $\beta_1 \in B_{y_0}(X_s, \varphi)$, either $\beta_1$ is missing at $y_0$ or there is an edge $f \in E(y_0,y_0')$ of color $\beta_1$ for some $y_0'\in X_s\setminus\{x\}$. In the latter case, since $\beta_1 \notin \overline\varphi(x)$, we may apply the above observation to make $\theta$ missing at $y_0'$ and then recolor $f$ with $\theta$. In either case, $\beta_1$ is now missing at $y_0$. Thus we may uncolor $e_1$ and color $e_0$ with $\beta_1$. These changes preserve $\overline\varphi(x)$ and involve only the colors $\theta$, $\beta_1$ and possibly $\lambda$, none of which belongs to $Q\cup\{\beta_2,\ldots,\beta_n\}$.
Consequently, every color class in $Q$ is preserved and $(y_1,e_1,\ldots,y_n,e_n)$ remains admissible under the resulting coloring.

\medskip
\noindent\textbf{Case 2.} The first step is of type~(A2).

Since $\beta_1\in B_{z_1}(X_s, \varphi)$, $\varphi(e_1)=\beta_1$ and $e_1\in E(x,y_1)$, we have $z_1\ne y_1$. Either $\beta_1 \in \overline\varphi(z_1)$ or there is an edge $f\in E(z_1,z_1')$ of color $\beta_1$ for some $z_1'\in X_s\setminus\{x\}$. In the latter case, since $\beta_1\notin\overline\varphi(x)$, we may apply the above observation to make $\theta$ missing at $z_1'$. If $\alpha_1$ is present at $z_1'$, interchange $\theta$ and $\alpha_1$ on the $(\theta,\alpha_1)$-chain through $z_1'$.
By the above observation, this Kempe change avoids $x$, $y_0$ and $f_1$, and makes $\alpha_1$ missing at $z_1'$.
We then apply the observation again, if necessary, with respect to the resulting coloring to make $\theta$ missing at $z_1'$. Since $\alpha_1\in Q$, the last Kempe change does
not involve $\alpha_1$. Thus both $\theta$ and $\alpha_1$ are now missing at $z_1'$, while the colors of $f$ and $f_1$
remain unchanged. Let $\varphi'$ denote the resulting coloring, where $\varphi'=\varphi$ if $\beta_1 \in \overline\varphi(z_1)$.

By Lemma~\ref{lem:pair}(a), $B_{z_1}(X_s,\varphi') \cap B_{y_0}(X_s, \varphi') = \emptyset$. Since $\beta_1\in B_{z_1}(X_s,\varphi')$, we have $\beta_1 \in \varphi'(y_0)$. Let $C:=P_{y_0}(\theta,\beta_1,\varphi')$.  If $\beta_1\in\overline{\varphi'}(z_1)$, then
$\theta\in\varphi'(z_1)$ by Lemma~\ref{lem:pair}(a).
Otherwise, $\theta\in\overline{\varphi'}(z_1')$ and
$\varphi'(f)=\beta_1$. We claim that $C$ ends at $z_1$ in the former case and at $z_1'$ with last edge $f$ in the latter case. Suppose not. Since the corresponding vertex $z_1$ or $z_1'$ is an endvertex of its $(\theta,\beta_1)$-chain, it does not belong to $C$. Let $\varphi''$ be the coloring obtained from $\varphi'$ by interchanging $\theta$ and $\beta_1$ on $C$. Then $\beta_1\in\overline{\varphi''}(y_0) \cap B_{z_1}(X_s,\varphi'')$. Since $\alpha_1\notin\{\theta,\beta_1\}$, we have $\varphi''(f_1)=\alpha_1\in\overline{\varphi''}(x)$,
contrary to Lemma~\ref{lem:pair}(a).
If $x \notin V(C)$, interchange $\theta$ and $\beta_1$
on $C$, uncolor $e_1$ and color $e_0$ with $\beta_1$. The resulting coloring satisfies all the required properties. Thus we may assume that $x\in V(C)$. Since $\theta, \beta_1 \in \varphi'(x)$, $x$ is an internal vertex of $C$. As $\varphi'(e_1)=\beta_1$, we have $e_1 \in E(C)$. Uncolor $e_1$ and interchange $\theta$ and $\beta_1$ on the component of $C-e_1$ containing $y_0$.

If $y_0$ and $y_1$ belong to the same component of $C-e_1$, then $\beta_1$ is missing at both $x$ and $y_0$, and hence we may color $e_0$ with $\beta_1$. The resulting coloring preserves $\overline\varphi(x)$.

Otherwise, $x$ belongs to the same component as $y_0$ in $C-e_1$, and hence $\beta_1$ is missing at $y_0$ and $\theta$ is missing at $x$. If $C$ ends at $z_1$, then $z_1$ belongs to the component of $C-e_1$ not containing $y_0$. Otherwise, $C$ ends at $z_1'$ and $f\in E(C-e_1)$, so $z_1$ and $z_1'$ belong to the same component of $C-e_1$. In either case, $z_1$ is unaffected by the color interchange on the component of $C-e_1$ containing $y_0$. 
Recall that if $f$ exists, then $\alpha_1 \in \overline{\varphi'}(z_1')$, and the preceding color interchange does not involve $\alpha_1$.
Thus we may simultaneously color $e_0$ with $\alpha_1$, recolor $f_1$ with $\beta_1$, and recolor $f$ with $\alpha_1$ if $f$ exists. The resulting coloring is proper, and the set of colors missing at $x$ becomes $(\overline\varphi(x)\setminus\{\alpha_1\})\cup\{\theta\}$.

In both cases, every color class in $(Q\setminus\{\alpha_1\})\cup \{\beta_2,\ldots,\beta_n\}$ is preserved.
Since all labels of $(y_1,e_1,\ldots,y_n,e_n)$ belong to $Q\setminus\{\alpha_1\}$, this sequence remains admissible under the resulting coloring of $G-e_1$.

Taking $Q = P \cup \{\rho\}$, by Cases~1 and~2, we obtain
$\varphi^*\in\mathcal C^\Delta(G-e_1)$ such that
$(y_1,e_1,\ldots,y_n,e_n)$ remains admissible. Since $\rho\in Q\setminus P$, its color class is preserved, that is, $(\varphi^*)^{-1}(\rho)=\varphi^{-1}(\rho)$. Thus $\rho\in\overline{\varphi^*}(x)$. Since $\rho \notin P$, applying the induction hypothesis to the admissible
sequence $(y_1,e_1,\ldots,y_n,e_n)$ with respect to
$\varphi^*$ yields $\psi\in\mathcal C^\Delta(G-e_n)$
such that $\psi^{-1}(\rho)= (\varphi^*)^{-1}(\rho) =\varphi^{-1}(\rho)$. This proves (a).

To prove (b), note that $\rho\in\overline\psi(x)$
since $\psi^{-1}(\rho)=\varphi^{-1}(\rho)$.
By criticality, $\rho \in \psi(y_n)$, and hence there is an edge $f^*\in E(y_n,w)$ with $\psi(f^*)=\rho$.
By Lemma~\ref{lem:pair}, we have $w\in X_h$ and
\[
\ell_{y_n},\ell_w\le d(x)-1,\qquad
\ell_{y_n}+\ell_w
\le d(x)-2+\mu(xy_n)+\mu(xw).
\]
As $\psi^{-1}(\rho) = \varphi^{-1}(\rho)$, we know $\varphi(f^*)=\rho$. It remains to show that
\[
B_{y_n}(X_s,\varphi)\cap\overline\varphi(x)
=B_w(X_s,\varphi)\cap\overline\varphi(x)
=\emptyset.
\]
Suppose, to the contrary, that there is a color $\gamma\in B_v(X_s,\varphi)\cap\overline\varphi(x)$ for some $v\in\{y_n,w\}$. Since $\psi^{-1}(\rho)=\varphi^{-1}(\rho)$,
Lemma~\ref{lem:pair}(a) applied to $e_n$ and $\psi$ implies
that $\gamma\ne\rho$. Moreover, $v\notin\{x,y_0\}$ since $v\in X_h$ and $B_{y_0}(X_s,\varphi)\cap\overline\varphi(x)
=\emptyset$ by Lemma~\ref{lem:pair}(a).

If the first step is of type~(A1), or is of type~(A2) with $\gamma \ne \alpha_1$, we apply the preceding reduction with
$Q = P\cup\{\rho,\gamma\}$. Since $|P| \le d(x)-1$, we have $|Q| \le d(x)+1$. Let $\sigma$ be the resulting coloring of $G-e_1$. Since the color classes of $\rho$ and $\gamma$ are preserved, we have $\sigma(f^*)=\rho$, $\rho \in \overline{\sigma}(x)\setminus P$ and $\gamma \in B_v(X_s,\sigma) \cap \overline\sigma(x)$. However, by the induction hypothesis applied to $(y_1,e_1,\ldots,y_n,e_n)$ with respect to $\sigma$, we have $B_v(X_s,\sigma) \cap \overline\sigma(x) = \emptyset$, a contradiction.

Hence the first step is of type~(A2) and $\gamma=\alpha_1$.
We now show that there exists a coloring of $G-e_0$ under which $(y_0,e_0,\ldots,y_n,e_n)$ remains admissible, the color class of $\rho$ is preserved, and some color $\lambda \in \overline\varphi(x)\setminus(P\cup\{\rho\})$ belongs to $B_v(X_s)$. For this purpose, take $Q=P\cup\{\rho\}$.

If $\alpha_1 \in \overline\varphi(v)$, we may make $\theta$
missing at $v$ by interchanging $\theta$ and $\alpha_1$
on the $(\theta,\alpha_1)$-chain through $v$ if necessary.
Let $\lambda\in\overline\varphi(x)\setminus Q$.
If $\lambda$ is present at $v$, interchange $\theta$
and $\lambda$ on the $(\theta,\lambda)$-chain through $v$.
Thus $\lambda$ is now missing at $v$.

Otherwise, there is an edge $g \in E(v,v')$ of color
$\alpha_1$ for some $v' \in X_s\setminus\{x\}$.
By the above observation, we may make $\theta$ missing at $v'$ without changing the color of $f_1$. Then, interchanging $\theta$ and $\alpha_1$ on the $(\theta,\alpha_1)$-chain through $v'$ gives $g$ color $\theta$. Since $v'\in X_s$ and $g$ now has color $\theta \notin \overline\varphi(x)$, at most $m-1$ colors in $\overline\varphi(x)\setminus Q$ are present at $v'$. Since $|\overline\varphi(x)\setminus Q| \ge m$, there is a color $\lambda \in \overline\varphi(x)\setminus Q$ missing at $v'$ in the resulting coloring. Interchanging $\theta$ and $\lambda$ on the $(\theta,\lambda)$-chain through $v'$ gives $g$ color $\lambda$.

In either case, all Kempe changes avoid $x$ and $y_0$
and preserve the color classes of all colors in $(Q\setminus\{\alpha_1\}) \cup \{\beta_1,\ldots,\beta_n\}$. Moreover, the color of $f_1$ remains unchanged. Let $\varphi'$ be the resulting coloring of $G-e_0$. Hence $(y_0,e_0,\ldots,y_n,e_n)$ remains admissible with respect to $\varphi'$, and $\lambda \in B_v(X_s,\varphi') \cap \overline{\varphi'}(x)$. Since $\lambda \ne \alpha_1$, we may apply the argument for $\gamma \ne \alpha_1$ to $\varphi'$, with $\lambda$ in place of $\gamma$ and $Q=P\cup\{\rho,\lambda\}$, yielding a contradiction. This proves (b) and completes the proof.
\end{proof}

\subsection{Construction of an auxiliary tree}

Throughout the remainder of this section, fix
$y_0\in N(x)$, $e_0\in E(x,y_0)$ and
$\varphi\in\mathcal C^\Delta(G-e_0)$.

By Lemma~\ref{lem:change}, for each admissible sequence
with respect to the fixed coloring $\varphi \in \mathcal C^\Delta(G-e_0)$ and each color $\rho \in \overline\varphi(x)$ not used as a label of the sequence, we obtain an edge $f \in E(u,v)$ with $\varphi(f) = \rho$ and $u,v \in X_h$ satisfying the inequalities in Lemma~\ref{lem:pair}(b). However, Lemma~\ref{lem:change} does not guarantee that $p_u+p_v<2(\mu(xu)+\mu(xv))$, and hence $f$ need not belong to $\mathcal E_x$. To find sufficiently many edges in $\mathcal E_x$, we construct the following auxiliary tree.

Let $T$ be a rooted tree with root $y_0$ and $V(T)\subseteq N(x)$. For each $z\in V(T)\setminus\{y_0\}$, we specify an edge in $E(x,z)$ and a step of type~(A1) or~(A2) from its parent to $z$. We require that each path from $y_0$ to a vertex of $T$, together with the specified edges and steps, form an admissible sequence with respect to $\varphi$. Note that the edges of $T$ need not be edges of $G$.

Since $\overline\varphi(y_0)\ne\emptyset$ and $\overline\varphi(y_0)\cap\overline\varphi(x)=\emptyset$, there is an edge $e_1 \in E(x,y_1)$ with $y_1 \ne y_0$ such that $\varphi(e_1) \in \overline\varphi(y_0)$. Thus $(y_0,e_0,y_1,e_1)$ is an admissible sequence with a step of type~(A1). Starting with this step, we extend $T$ until it is maximal. Let $P_T$ be the set of all labels used in $T$. Since at least one edge of $T$ corresponds to a step of type~(A1), we have
$|P_T|\le |V(T)|-2\le |N(x)|-2$. Consequently,
$ |\overline\varphi(x)\setminus P_T| \ge \Delta+3-d(x)-|N(x)|$. 

Fix an arbitrary color $\rho \in \overline\varphi(x)\setminus P_T$. Let $E_\rho$ be the set of edges of color $\rho$ under $\varphi$ having at least one endvertex in $V(T)$. By Lemma~\ref{lem:change}(b),
we have $V(T)\subseteq V_G(E_\rho)\subseteq X_h$,
and the endvertices of each edge in $E_\rho$ satisfy
the inequalities in Lemma~\ref{lem:pair}(b).
Moreover, $B_v(X_s,\varphi)\cap\overline\varphi(x) = \emptyset$ for every $v\in V_G(E_\rho)$. Since the sets $E_\rho$, $\rho\in\overline\varphi(x) \setminus P_T$, are pairwise disjoint, it remains to show
that $E_\rho\cap\mathcal E_x \ne \emptyset$.

Let $W$ consist of $V_G(E_\rho)$ together with all vertices $z_i$ specified in the steps of type~(A2) of $T$. For each $v\in W \setminus V(T)$, there is a vertex $y\in V(T)$ and an edge in $E(y,v)$ whose color belongs to $\overline\varphi(x)$ and is not a label on the path from $y_0$ to $y$. Thus, by Lemma~\ref{lem:change}(b), we have $W \subseteq X_h$ and $B_v(X_s,\varphi)\cap \overline\varphi(x) = \emptyset$ for every $v \in W$. We claim that
\[
\bigcup_{v\in W} B_v(X_s, \varphi) \subseteq
\{\varphi(f): f\in E(x,V(T))\setminus\{e_0\}\}.
\]
Indeed, let $\beta\in B_v(X_s,\varphi)$ for some $v\in W$. Since $\beta\notin\overline\varphi(x)$, there is an edge $e\in E(x,z)$ with $\varphi(e)=\beta$. Suppose that $z\notin V(T)$. If $v\in V(T)$, we can add $z$ to $T$ by a step of type~(A1) from $v$. Otherwise, we can add $z$ to $T$ by a step of type~(A2) from $y$. Both cases contradict the maximality of $T$.

We next show that the sets $B_v(X_s,\varphi)$, $v\in W$, are pairwise disjoint. For $v\in W$ and $c\in B_v(X_s,\varphi)$, let $v'=v$ if $c\in\overline\varphi(v)$; otherwise, let
$v'\in X_s\setminus\{x\}$ be the vertex such that $\varphi(g)=c$ for some $g\in E(v,v')$. We call $v'$ the vertex associated with $c$ at $v$. Note that each step of $T$ with a specified edge in $E(x,z)$ of color $\beta$ has a specified vertex $v\in W$ satisfying $\beta\in B_v(X_s,\varphi)$, namely the parent of $z$ in (A1) or the vertex $z_i$ in (A2). 

Let $U:=\overline\varphi(x)\setminus(P_T\cup\{\rho\})$. Since $|P_T|\le d(x)-2$ and $d(x)\le m$, we have $$|U|=\Delta-d(x)-|P_T| \ge\Delta+2-2d(x)\ge m+2.$$

Let $c\in B_v(X_s,\varphi)$ for some $v \in W$. If $c$ is used as the color of a specified edge incident with $x$ in a step of $T$, we take $v$ to be the specified
vertex for that step. Let $v'$ be the vertex associated with $c$ at $v$. Let $\lambda\in U$. If $v'\in X_s$, we further require that $\lambda\in\overline\varphi(v')$, which is possible
since $|U|\ge m+2>d(v')$. We show that $P_x(c,\lambda,\varphi)$ has endvertices $x$ and $v'$.

Since $B_v(X_s,\varphi)\cap\overline\varphi(x) = \emptyset$, we have $c \in \varphi(x)$. If $v'=v$, then $c \in \overline\varphi(v')$ and $\lambda \in \varphi(v')$, as $\lambda \in \overline{\varphi}(x)$. Otherwise, $v' \in X_s\setminus\{x\}$, and hence
$c \in \varphi(v')$ and by the choice of $\lambda$, $\lambda\in\overline\varphi(v')$. Thus $x$ and $v'$ are endvertices of their respective $(c,\lambda)$-chains. Suppose, to the contrary, that $x\notin V(P_{v'}(c,\lambda,\varphi))$. If $c$ is the color of a specified edge incident with $x$ in a step of $T$, consider the admissible sequence corresponding to the path from $y_0$ to the parent of that step (if the step is of type~(A2), its labeled edge allows us to apply Lemma~\ref{lem:change}(b) at $v$). If no such step exists, consider the path from $y_0$ to $v$ if $v\in V(T)$, or the path from $y_0$ to a vertex $y\in V(T)$ joined to $v$ by an edge whose color belongs to $\overline\varphi(x)$ and is not used as a label on this path. Interchange $c$ and $\lambda$ on $P_{v'}(c,\lambda,\varphi)$ and denote the resulting
coloring by $\varphi'$. Since neither $c$ nor $\lambda$ is used as a specified edge color of the chosen sequence or belongs to $P_T\cup\{\rho\}$, the sequence remains admissible with respect to $\varphi'$ and Lemma~\ref{lem:change}(b) still applies at $v$. However, by the definition of $v'$ and since the Kempe change avoids $x$, we have $\lambda \in B_v(X_s,\varphi')\cap\overline{\varphi'}(x)$, contrary to Lemma~\ref{lem:change}(b). Thus $P_x(c,\lambda,\varphi)$ has endvertices $x$ and $v'$.

\begin{claim}\label{cl:disjoint}
If $u, v\in W$ are distinct, then $B_u(X_s, \varphi)\cap B_v(X_s, \varphi)=\emptyset$.
\end{claim}

\begin{proof}
Suppose, to the contrary, that there is a color
$c\in B_u(X_s,\varphi)\cap B_v(X_s,\varphi)$. If $c$ is the color of a specified edge incident with $x$ in a step of $T$, we may assume that $u$ is the specified vertex for that step. Let $u'$ and $v'$ be the vertices associated with $c$ at $u$ and $v$, respectively. Since the edges of color $c$ form a matching and $u,v$ are distinct high vertices, we have $u'\ne v'$.

We first show that we may assume that some color
$\gamma \in U$ is missing at every vertex in
$\{u',v'\}\cap X_s$. If $|\{u',v'\}\cap X_s|\le1$, this follows from $|U| \ge m+2$. It remains to consider the case where $u',v'\in X_s$ and no color in $U$ is missing at both $u'$ and $v'$. Since $u',v'\in X_s$, by the definition of the associated vertices, we have $c \in \varphi(u')\cap\varphi(v')$. Together with $U\subseteq\varphi(u')\cup\varphi(v')$ and $d(u'),\ d(v')\le m$, this gives 
\[
|(\varphi(u')\cup\varphi(v'))\setminus(U\cup\{c\})|
\le 2m-2-|U|
=2m-2-\Delta+d(x)+|P_T|
\le |P_T|-2.
\]
On the other hand, at least $|V(T)|-2\ge |P_T|$
distinct colors of the specified edges incident with $x$ are different from $c$, and none of these colors belongs to $U$. Hence there exists such a color
$\beta\in\overline\varphi(u')\cap\overline\varphi(v')$.

Let $w$ be the specified vertex for the step corresponding to $\beta$ and $w'$ the vertex associated with $\beta$ at $w$. Then $\beta \in B_w(X_s,\varphi)$. For $\gamma \in U$, with $\gamma \in \overline\varphi(w')$ whenever $w'\in X_s$, the above argument shows that $P_x(\beta,\gamma,\varphi)$ has endvertices $x$ and $w'$. Since $u', v' \in X_s$ and $\beta\in\overline\varphi(u')\cap\overline\varphi(v')$,
we have $w' \notin\{u',v'\}$. Consequently, $V(P_x(\beta,\gamma,\varphi))\cap\{u',v'\}=\emptyset$.
If $\gamma$ is present at $u'$ or $v'$, interchange
$\beta$ and $\gamma$ on the corresponding $(\beta,\gamma)$-chains, performing the interchange
only once if the two chains coincide. Let $\varphi'$ be the resulting coloring. Then $\gamma \in \overline{\varphi'}(u')\cap\overline{\varphi'}(v')$. These Kempe changes avoid $P_x(\beta,\gamma,\varphi)$
and hence preserve the colors at $x$ and the condition
$\beta\in B_w(X_s,\varphi')$. Since all other specified edge colors and the colors in $P_T\cup\{c,\rho\}$ are unaffected, all paths in $T$ remain admissible with respect to $\varphi'$. Thus, replacing $\varphi$ by $\varphi'$ if necessary, we may assume that $\gamma\in\overline\varphi(z)$ for every $z \in \{u',v'\}\cap X_s$.

Although $T$ need not remain maximal, all paths in $T$
remain admissible and every color class in $P_T\cup\{\rho\}$ is preserved. Hence, by Lemma~\ref{lem:change}(b), $B_z(X_s,\varphi)\cap\overline\varphi(x)=\emptyset$
for every $z\in W$. The above argument therefore shows that $P_x(c,\gamma,\varphi)$ has endvertices $x$ and $u'$. Since $v'\ne u'$ and $v'$ is an endvertex of
$P_{v'}(c,\gamma,\varphi)$, we have $x\notin V(P_{v'}(c,\gamma,\varphi))$. Interchange $c$ and $\gamma$ on $P_{v'}(c,\gamma,\varphi)$ and let $\psi$ be the resulting coloring. Since this Kempe change avoids $x$ and $u'$, all specified edges incident with $x$ retain their colors and $c\in B_u(X_s,\psi)$. Moreover, $\{c,\gamma\}\cap(P_T\cup\{\rho\})=\emptyset$.
Hence all paths in $T$ remain admissible with respect
to $\psi$, and the color classes of all colors in
$P_T\cup\{\rho\}$ are preserved. However, $\gamma \in B_v(X_s,\psi)\cap\overline\psi(x)$, contrary to Lemma~\ref{lem:change}(b).
\end{proof}

We are now ready to show that $E_\rho \cap\mathcal E_x\ne\emptyset$. By Claim~\ref{cl:disjoint} and the maximality of $T$, we have
$$\sum_{v\in V_G(E_\rho)}|B_v(X_s,\varphi)|
=\left|\bigcup_{v\in V_G(E_\rho)}B_v(X_s,\varphi)\right| \le |E(x,V(T))|-1
=\sum_{v\in V(T)}\mu(xv)-1.$$
Since $y_0\in V(T)\subseteq V_G(E_\rho)$, by the definition
of $B_v(X_s,\varphi)$, we have
\[
\sum_{v\in V_G(E_\rho)}\bigl(p_v-\mu(xv)\bigr)+1
=\sum_{v\in V_G(E_\rho)}|B_v(X_s,\varphi)|
\le\sum_{v\in V(T)}\mu(xv)-1.
\]
Consequently,
\[
\begin{aligned}
\sum_{v\in V_G(E_\rho)}\bigl(2\mu(xv)-p_v\bigr)
&\ge 2+\sum_{v\in V_G(E_\rho)}\mu(xv)
-\sum_{v\in V(T)}\mu(xv)\\
&=2+\sum_{v\in V_G(E_\rho)\setminus V(T)}\mu(xv)\\
&\ge2.
\end{aligned}
\]
Since $E_\rho\subseteq\varphi^{-1}(\rho)$ is a matching, each vertex in $V_G(E_\rho)$ is incident with exactly one edge in $E_\rho$. Hence there exists an edge $f \in E_\rho$ with endvertices $u$ and $v$ such that $p_u+p_v < 2\bigl(\mu(xu)+\mu(xv)\bigr)$.
Thus $f \in\mathcal E_x \cap E_\rho$. This completes the proof of Lemma~\ref{lem:main}.

\section*{Concluding remarks}

We characterize the graphs attaining equality in
Theorem~\ref{thm:main} with $X_s\ne\emptyset$. Let $G$ be an edge-$\Delta$-critical graph with $\overline d(G)=2H$ and $X_s\ne\emptyset$, and let $x\in X_s$. Since discharging preserves the total charge and $M_2(v) \ge 2H$ for every $v\in V(G)$, we have $M_2(x)=2H$. By the proof of Theorem~\ref{thm:main},
\[
M_2(x) \ge
2H+\frac{2(|N(x)|-2)(2d(x)-|N(x)|+2)}
{3(\Delta+1-d(x))}.
\]
Since $2\le |N(x)|\le d(x)$, equality implies that
$|N(x)|=2$. Let $N(x)=\{y,z\}$.

By Lemma~\ref{lem:main}, we may choose $\Delta+1-d(x)$
distinct edges in $\mathcal E_x$ whose endvertices
satisfy the inequalities in Lemma~\ref{lem:pair}(b). For each such edge with endvertices $u$ and $v$, the charge sent to $x$ under Rule~2 is at least
\[
\frac{2(H-d(x))}{\Delta+1-d(x)}
+\frac{2(2d(x)-2-\ell_u-\ell_v)}
{3(\Delta+1-d(x))}.
\]
Since $M_1(x)=2d(x)$ and $M_2(x)=2H$, equality forces $\ell_u+\ell_v=2d(x)-2$. Together with $\ell_u+\ell_v \le d(x)-2+\mu(xu)+\mu(xv)$, this implies that $\mu(xu)+\mu(xv)=d(x)$, and hence $\{u,v\}=\{y,z\}$.

Thus the $\Delta+1-d(x)$ chosen edges all join $y$
and $z$. Together with the $d(x)$ edges incident with
$x$, they form a subgraph consisting of $\Delta+1$
pairwise adjacent edges. By the edge-criticality of $G$, this subgraph coincides with $G$. Consequently, $V(G)=\{x,y,z\}$ and $|E(G)|=\Delta+1$. Since the maximum degree of $G$ is $\Delta$, we have
$\min\{\mu(xy),\mu(xz),\mu(yz)\} =|E(G)|-\Delta=1$. Hence $G$ is obtained from a triangle by adding parallel edges to at most two of its edges.

\section*{Formal verification}
The main theorem and all lemmas and claims in this paper have been formally verified in Lean~4. The formalization and verification report are available at \url{https://github.com/yuyingma97/Average-Degree-Conjecture/releases/tag/v1.0.0}.


\begin{thebibliography}{99}

\bibitem{CC}
Y. Cao and G. Chen, On the average degree of edge chromatic critical graphs, \emph{J. Combin. Theory Ser. B} \textbf{147} (2021), 299--338.

\bibitem{CCII}
Y. Cao and G. Chen, On the average degree of edge chromatic critical graphs II, \emph{J. Combin. Theory Ser. B} \textbf{145} (2020), 470--486.

\bibitem{CCJLL}
Y. Cao, G. Chen, S. Jiang, H. Liu and F. Lu, Average degrees of edge-chromatic critical graphs, \emph{Discrete Math.} \textbf{342} (2019), 1613--1623.

\bibitem{CLMZ}
Y. Cao, R. Luo, Z. Miao and Y. Zhao, The average degree of edge chromatic critical graphs with maximum degree seven, \emph{J. Graph Theory} \textbf{103} (2023), 517--541.

\bibitem{CFS}
G. Chen, F. Folz and S. Shan, Sharp bounds for the Overfull Conjecture in graphs and multigraphs, \href{https://arxiv.org/abs/2611.32763}{arXiv:2611.32763} (2026).

\bibitem{CHYZ}
G. Chen, Y. Hao, X. Yu and W. Zang, A short proof of the Goldberg--Seymour conjecture, \href{https://arxiv.org/abs/2407.09403}{arXiv:2407.09403} (2024).

\bibitem{CJZ}
G. Chen, G. Jing and W. Zang, Proof of the Goldberg--Seymour conjecture on edge-colorings of multigraphs, \emph{J. Combin. Optim.} \textbf{50} (2025), \href{https://doi.org/10.1007/s10878-025-01348-6}{Article 23}.

\bibitem{CMSW}
G. Chen, Y. Ma, Y. Su and S. Wang, Average degrees of edge-$\Delta$-critical multigraphs, \href{https://arxiv.org/abs/2606.12271}{arXiv:2606.12271} (2026).

\bibitem{ClarkHaile}
L. H. Clark and D. Haile, Remarks on the size of critical edge-chromatic graphs, \emph{Discrete Math.} \textbf{171} (1997), 287--293.

\bibitem{Fiorini}
S. Fiorini, Some remarks on a paper by Vizing on critical graphs, \emph{Math. Proc. Cambridge Philos. Soc.} \textbf{77} (1975), 475--483.

\bibitem{FW}
S. Fiorini and R. J. Wilson, \emph{Edge-Colourings of Graphs}, Research Notes in Mathematics, vol.~16, Pitman, London, 1977.

\bibitem{Haile}
D. Haile, Bounds on the size of critical edge-chromatic graphs, \emph{Ars Combin.} \textbf{53} (1999), 85--96.

\bibitem{Jakobsen}
I. T. Jakobsen, On critical graphs with chromatic index 4, \emph{Discrete Math.} \textbf{9} (1974), 265--276.

\bibitem{Jing}
G. Jing, On edge coloring of multigraphs, \href{https://arxiv.org/abs/2308.15588v7}{arXiv:2308.15588v7} (2026).

\bibitem{Kayathri}
K. Kayathri, On the size of edge-chromatic critical graphs, \emph{Graphs Combin.} \textbf{10} (1994), 139--144.

\bibitem{Kierstead}
H. A. Kierstead, On the chromatic index of multigraphs without large triangles, \emph{J. Combin. Theory Ser. B} \textbf{36} (1984), 156--160.

\bibitem{LMZ}
R. Luo, L. Miao and Y. Zhao, The size of edge chromatic critical graphs with maximum degree 6, \emph{J. Graph Theory} \textbf{60} (2009), 149--171.

\bibitem{MS}
L. Miao and Q. Sun, On the size of critical graphs with maximum degree 8, \emph{Discrete Math.} \textbf{310} (2010), 2215--2218.

\bibitem{SZ}
D. P. Sanders and Y. Zhao, On the size of edge chromatic critical graphs, \emph{J. Combin. Theory Ser. B} \textbf{86} (2002), 408--412.

\bibitem{SSTF}
M. Stiebitz, D. Scheide, B. Toft and L. M. Favrholdt, \emph{Graph Edge Coloring: Vizing's Theorem and Goldberg's Conjecture}, John Wiley \& Sons, Hoboken, NJ, 2012.

\bibitem{vizing1968}
V. G. Vizing, Some unsolved problems in graph theory, \emph{Russian Math. Surveys} \textbf{23} (1968), no. 6, 125--141.

\bibitem{WoodallI}
D. R. Woodall, The average degree of an edge-chromatic critical graph, \emph{Discrete Math.} \textbf{308} (2008), 803--819.

\bibitem{Woodall}
D. R. Woodall, The average degree of an edge-chromatic critical graph II, \emph{J. Graph Theory} \textbf{56} (2007), 194--218. \href{https://doi.org/10.1002/jgt.22501}{Erratum}, \emph{J. Graph Theory} \textbf{92} (2019), 488--490.

\end{thebibliography}
\end{document}